\documentclass[11pt,a4paper]{article}
\usepackage[a4paper,margin=1in]{geometry}

\usepackage{amssymb}
\usepackage{amsmath}
\usepackage{amsthm}
\usepackage[all]{xy}
\usepackage{empheq}

\theoremstyle{plain}
\newtheorem*{mainthm}{Main Theorem}
\newtheorem{thm}{Theorem}[section]
\newtheorem{prop}[thm]{Proposition}
\newtheorem{lem}[thm]{Lemma}

\makeatletter
\let\c@equation\c@thm
\makeatother

\theoremstyle{definition}
\newtheorem{dfn}[thm]{Definition}
\newtheorem{rem}[thm]{Remark}
\newtheorem*{notations}{Notations}

\title{On the maximal unramified pro-2-extension over the cyclotomic $\mathbb{Z}_{2}$-extension of imaginary cyclic quartic fields}
\author{Haruma Sasaki}
\date{}

\begin{document}

\maketitle

\begin{abstract}
    For the cyclotomic $\mathbb{Z}_{2}$-extension $k_{\infty}$ of an imaginary cyclic quartic field $k$, we consider the Galois Group $G(k_{\infty})$ of the maximal unramified pro-2-extension over $k_{\infty}$. In this paper, we obtain a complete classification of imaginary cyclic quartic fields such that $G(k_{\infty})$ is abelian or metacyclic pro-2-group, and determine the structure of $G(k_{\infty})$ in each of these cases.
\end{abstract}

\section{Introduction}

\quad\; Let $p$ be a prime number. For a number field $k$, we denote by $G(k)=\mathrm{Gal}(\mathcal{L}(k)/k)$ the Galois group of the maximal unramified pro-$p$-extension $\mathcal{L}(k)$ of $k$. The sequence of the fixed fields corresponding to the commutator series of $G(k)$ is a classic object called $p$-class field tower of $k$. The abelianization of $G(k)$ is the Galois group  of the maximal unramified abelian pro-$p$-extension $L(k)$ over $k$ and, by class field theory, is isomorphic to the Sylow $p$-subgroup $A(k)$ of the ideal class group of $k$. If $A(k)$ is a cyclic, $G(k)$ is abelian and hence is a finite group. On the other hand, by Golod-\v{S}afarevi\v{c}, it is well known that there exist infinitely many number fields $k$ such that $G(k)$ is infinite. Thus, $G(k)$ can be either finite or infinite, and its structure is in general difficult to determine.

We now consider the Galois group $G(k_{\infty})$ over a $\mathbb{Z}_{p}$-extension $k_{\infty}/k$ for a number field $k$. As in Iwasawa theory, one expects $G(k_{\infty})$ to provide a good information on the structure of $G(k_{n})$ where $k_{n}/k$ is a finite cyclic subextension contained in $k_{\infty}$. In particular, the abelianization of $G(k_{\infty})$ can be identified with the Iwasawa module $X(k_{\infty})$, which is isomorphic to the projective limit $\varprojlim A(k_{n})$ with respect to the norm mappings. Moreover $G(k_{\infty})$ is also a main object of non-abelian Iwasawa theory \cite{BB}. However, as in the case of number fields, determining the structure of $G(k_{\infty})$ in general is difficult. One approach to this problem is to consider the question of when $G(k_{\infty})$ is abelian or metacyclic.

Several results on this problem have been obtained on the cyclotomic $\mathbb{Z}_{p}$-extension. For any prime $p$, an imaginary quadratic field $k$ for which $G(k_{\infty})$ is abelian have been completely classified \cite{A}\cite{Z}. In particular, many results are known for $p=2$. In \cite{AA}, $\mathbb{Q}(\sqrt{-1},\sqrt{d})$ is taken as the base field. For metacyclic groups, which can be nonabelian, the results of an imaginary quadratic field and $\mathbb{Q}(\sqrt{-q},\sqrt{d})$ have been given by \cite{B} and \cite{T}, respectively. All of these fields are CM-fields, while a real quadratic field and a real biquadratic field are considered in \cite{R}\cite{X}\cite{Y}. As we have seen, many results have been obtained for a number field such that Galois group over $\mathbb{Q}$ is isomorphic to $\mathbb{Z}/2\mathbb{Z}$ or $\mathbb{Z}/2\mathbb{Z}\oplus\mathbb{Z}/2\mathbb{Z}$. On the other hand, little is known about an imaginary cyclic quartic field, possibly because the limited information available about its intermediate fields makes it difficult to determine its unit group.

In this paper, taking an imaginary cyclic quartic field $k$ as the base field, we consider the case that $p=2$ and $k_{\infty}$ is the cyclotomic $\mathbb{Z}_{2}$-extension of $k$. We will classify all imaginary cyclic quartic fields $k$ for which $G(k_{\infty})$ is abelian or a metacyclic.

Let $k$ be an imaginary cyclic quartic extension of $\mathbb{Q}$. By \cite{G}, there are unique integers $D$, $A$, $B$ and $m$ such that \\
 \centerline{$k=\mathbb{Q}(\sqrt{-m(D+A\sqrt{D})}) \;\mathrm{or}\; \mathbb{Q}(\sqrt{-m(D+B\sqrt{D})})$.}
 where $D=A^{2}+B^{2}$ is a square-free with $A>0$ and $B>0$, and $m$ is a positive square-free odd and relatively prime to $D$. 
Conversely, for $D$, $A$, $B$ and $m$ satisfying the above conditions, $\mathbb{Q}(\sqrt{-m(D+A\sqrt{D})})$, $\mathbb{Q}(\sqrt{-m(D+B\sqrt{D})})$ are imaginary cyclic quartic fields. 

In the case $D=2$ (i.e. $A=B=1$), the cyclotomic $\mathbb{Z}_{2}$-extension of $k=\mathbb{Q}(\sqrt{-m(2+\sqrt{2})})$ and $\mathbb{Q}(\sqrt{-m})$ coincide. It is known that there is a complete classification of $\mathbb{Q}(\sqrt{-m})$ such that $G(\mathbb{Q}_{\infty}(\sqrt{-m}))$ is abelian or metacyclic (cf. \cite{A}\cite{B}).

For this reason, we consider $D\ne2$. If $D=A^{2}+B^{2}$, then $2D=(A-B)^{2}+(A+B)^{2}$, and so we assume that $D$ is odd. By this assumption, we regard $A$ as odd and $B$ as even, and any prime number $\ell$ dividing $D$ is congruent to $1\;\mathrm{mod}\;4$ from Fermat's theorem on sums of two squares (cf.\cite[p.49, Exercise2.10.]{FF}). In view of our purpose, we only need to consider the following imaginary cyclic quartic fields: $\mathbb{Q}(\sqrt{-m(D+A\sqrt{D})})$, $\mathbb{Q}(\sqrt{-m(D+B\sqrt{D})})$, $\mathbb{Q}(\sqrt{-m(2D+(A-B)\sqrt{2D})})$, $\mathbb{Q}(\sqrt{-m(2D+(A+B)\sqrt{2D})})$.

\begin{lem}\label{four fields common cyclotomi}
The above four fields have the same cyclotomic $\mathbb{Z}_{2}$-extension.

\end{lem}

\begin{proof}
 By \cite{L}, $m(D+B\sqrt{D})\cdot 2m(D+A\sqrt{D})=m^{2}(D+(A+B)\sqrt{D})^{2}$, we have $k=\mathbb{Q}\allowbreak(\sqrt{-2m(D+A\sqrt{D})})$. therefore $\mathbb{Q}(\sqrt{-m(D+A\sqrt{D})})$ and $k$ have the same cyclotomic $\mathbb{Z}_{2}$-extension. Similarly for $\mathbb{Q}(\sqrt{-m(2D+(A-B)\sqrt{2D})})$ and $\mathbb{Q}(\sqrt{-m(2D+(A+B)\sqrt{2D})})$. \\Here, we see that $\mathbb{Q}(\sqrt{-m(2D+(A-B)\sqrt{2D})})\subset k_{2}=k(\sqrt{2+\sqrt{2}})$ from the following equality: 
 $-2m(2D+(A-B)\sqrt{2D})=\left(\sqrt{-m(D+A\sqrt{D})(2+\sqrt{2})}+\frac{mB\sqrt{2D}}{\sqrt{-m(D+A\sqrt{D})(2+\sqrt{2})}}\right)^{2}$. Hence we obtain $k_{\infty}=\mathbb{Q}_{\infty}(\sqrt{-m(2D+(A-B)\sqrt{2D})})$.
\end{proof}

By Lemma \ref{four fields common cyclotomi}, we may assume that $k=\mathbb{Q}(\sqrt{-m(D+B\sqrt{D})})$.

\begin{mainthm}\label{main Theorem}
  Let $D=\ell_{1}\ell_{2}\cdots\ell_{r}\;(\ell=\ell_{1})$ be a positive square-free odd integer where $\ell_{i}$ is a prime number congruent to $1\;\mathrm{mod}\;4$ and write $D=A^{2}+B^{2}$ where $A$ and $B$ are positive integers and $B$ is even. Let $m$ be a positive square-free odd integer relatively prime to $D$. Consider an imaginary cyclic quartic field\\
  \centerline{$k=\mathbb{Q}(\sqrt{-m(D+B\sqrt{D})})$}
  and the Galois group $G(k_{\infty})=\mathrm{Gal}(\mathcal{L}(k_{\infty})/k_{\infty})$ of the maximal unramified pro-$2$-extension $\mathcal{L}(k_{\infty})$ over the cyclotomic $\mathbb{Z}_{2}$-extension $k_{\infty}$ of $k$. Then the following statements hold$\mathrm{:}$

  \noindent$\cdot$ Case $1\mathrm{:}$ $D=\ell_{1}\ell_{2}\cdots\ell_{r}\;(r\ge2)$\\
   $\quad\quad$ There is no integer $m$ such that $G(k_{\infty})$ is abelian or metacyclic.

  \noindent$\cdot$ Case $2\mathrm{:}$ $D=\ell\;(r=1)$
  
  $\mathrm{(1)}$ $\ell \equiv 1 \;\mathrm{mod}\;8$\\
  $\quad\quad$ There is no integer $m$ such that $G(k_{\infty})$ is abelian or metacyclic.
   
  $\mathrm{(2)}$ $\ell \equiv 5 \;\mathrm{mod}\;8$\\
  $\quad\quad$ $G(k_{\infty})$ is abelian or metacyclic if and only if $m$ satisfies one of the following conditions:\\
    \centerline{$ \begin{cases}
        \text{$(\mathrm{i})$ $m=1$.}\\
        \text{$(\mathrm{ii})$ $m=p$ such that $p$ is a prime number with $p\ne\ell$ and $p\equiv5\;\mathrm{mod}\;8$.}\\
        \text{$\qquad \mathrm{(a)}\displaystyle\Big(\frac{p}{\ell}\Big)=1$, $\displaystyle\Big(\frac{p}{\ell}\Big)_{4}\Big(\frac{\ell}{p}\Big)_{4}=-1$, or}\\
        
         \text{$\qquad \mathrm{(b)}\displaystyle\Big(\frac{p}{\ell}\Big)=-1$, $|X(\mathbb{Q}_{\infty}(\sqrt{\ell},\sqrt{p}))|=1$.}\\

      \end{cases}$}

\quad In particular,\\
\centerline{$G(k_{\infty})\cong\begin{cases}
\text{$0$,} & \text{if $\mathrm{(i)}$ holds.}\\
\text{$\mathbb{Z}_{2}\oplus\mathbb{Z}_{2}$,} & \text{if $\mathrm{(ii)(a)}$ or $\mathrm{(ii)(b)}$ holds.}
\end{cases}$}
\end{mainthm}

\noindent Here, $\displaystyle\Big(\frac{\ast}{\ast}\Big)$ and $\displaystyle\Big(\frac{\ast}{\ast}\Big)_{4}$ denote the quadratic residue symbol and the biquadratic residue symbol, respectively, and $X(\mathbb{Q}_{\infty}(\sqrt{\ell},\sqrt{p}))$ denotes the Iwasawa module of the cyclotomic $\mathbb{Z}_{2}$-extension of $\mathbb{Q}(\sqrt{\ell},\sqrt{p})$.

\begin{rem}
  A pro-$2$ group $G$ is called metacyclic, if there exists a closed normal subgroup $H$ such that both $H$ and $G/H$ are cyclic. Hence, metacyclic groups can be non-abelian, for example, dihedral and generalized quaternion groups. 
  
  In general, for a number field $k$, $G(k_{\infty})$ can be ``abelian and nonmetacyclic" (cf. \cite{A}) or ``nonabelian and metacyclic" (cf. \cite{B}). However, if $k$ is an imaginary cyclic quartic field, then $G(k_{\infty})$ can only be ``$\mathbf{abelian}$ $\mathbf{and}$ $\mathbf{metacyclic}$" in terms of abelian and metacyclic.
\end{rem}

By computations using software Magma ver.2.29-4, we give some pairs $(\ell,p)$ satisfying the condition case 2 (2)(ii)(a) or (ii)(b) of main theorem. For (ii)(a), we have $(\ell,p)=(5,61)$, $(13,29)$, $(29,53)$. For (ii)(b), computations under the GRH (Generalized Riemann Hypothesis) give $(\ell,p)=(5,37)$, $(13,37)$, $(29,61)$.

\begin{notations}
  For $n\ge0$, we define $\pi_{n}=2+\zeta_{2^{n+2}}+\zeta_{2^{n+2}}^{-1}$ where $\zeta_{2^{n+2}}$ is a primitive $n$th root of unity. Let $\mathbb{Q}_{\infty}/\mathbb{Q}$ be the basic cyclotomic $\mathbb{Z}_{2}$-extension, and $\mathbb{Q}_{n}=\mathbb{Q}(\pi_{n})$ the $n$th layer. $\mathbb{Q}_{n}$ is the cyclic extension over $\mathbb{Q}$ of degree $2^{n}$ in $\mathbb{Q}_{\infty}$.  For a finite extension $k/\mathbb{Q}$, The composition $k_{\infty}=k\mathbb{Q}_{\infty}$ of $k$ and $\mathbb{Q}_{\infty}$ is the cyclotomic $\mathbb{Z}_{2}$-extension of $k$, and $k_{\infty}=\bigcup_{n\ge0}k_{n}$ where $k_{n}=k\mathbb{Q}_{n}$. We denote by $E(k)$ the unit group of algebraic integers in $k$, by $A(k)$ the Sylow 2-subgroup of the ideal class group of $k$ and by $D(k)$ the subgroup of $A(k)$ generated by ideal classes represented by some odd power of prime ideals of $k$ lying above $2$. 
  For a finite 2-group $G$, $|G|$ denotes the order of $G$. For an abelian pro-2 group $G$, we define $\mathrm{rank}\;G=\mathrm{dim}_{\mathbb{F}_{2}}G/G^{2}$.
\end{notations}

\section{Preliminaries}

\subsection{Kuroda's class number formula for CM fields}

\begin{dfn}[{\cite[p.355]{D}}] \label{V4extension of CM fields}
  An extension $L/K$ is called a $V_{4}$-extension of CM-fields if\\
  (1) $L/K$ is $V_{4}$-extension, that is $\mathrm{Gal}(L/K)\cong \mathbb{Z}/2\mathbb{Z}\oplus\mathbb{Z}/2\mathbb{Z}$,\\
  (2) Exactly two of the three quadratic subfields are CM-fields. 
\end{dfn}

\begin{rem}
  Suppose that $L/K$ is a $V_{4}$-extension of CM-fields, and let $K_{1},K_{2},K_{3}$ be its three quadratic subfields. If $K_{1}$ and $K_{2}$ satisfy condition (2) of Definition \ref{V4extension of CM fields}, $L^{+}=K_{3}$ and $K_{1}^{+}=K_{2}^{+}=K$ hold.
\end{rem}

Let $L$ be a CM-field with the maximal real subfield $L^{+}$ and $\mathrm{Cl}(L)$ be the ideal class group of $L$. We write $h^{-}(L)$ for the order of the kernel of the norm map from $\mathrm{Cl}(L)$ to $\mathrm{Cl}(L^{+})$. Since its norm map is surjective, $|\mathrm{Cl}(L)|=h^{-}(L)|\mathrm{Cl}(L^{+})|$. Let $\omega(L)$ be the order of the group of roots of unity in $L$ and $Q(L)=[E_{L}:\omega(L)E_{K}]\in\{1,2\}$ be Hasse's unit index.

\begin{thm}[{\cite[Proposition2]{D}}]\label{Theorem kuroda class number formula of CM field}
  Let $L/K$ be a $V_{4}$-extension of CM-fields. Then, \\
  \centerline{$h^{-}(L)=\displaystyle\frac{Q(L)}{Q(K_{1})Q(K_{2})}\frac{\omega(L)}{\omega(K_{1})\omega(K_{2})}h^{-}(K_{1})h^{-}(K_{2}) $.}
\end{thm}

We write $\omega_{2}(L)$ for the 2-part of $\omega(L)$. By Theorem \ref{Theorem kuroda class number formula of CM field}, we have
\begin{equation}\label{CM field class number formula}
\displaystyle|A(L)|=\frac{Q(L)}{Q(K_1)Q(K_{2})}\frac{\omega_{2}(L)}{\omega_{2}(K_{1})\omega_{2}(K_{2})}\frac{|A(K_{1})|}{|A(K)|}\frac{|A(K_{2})|}{|A(K)|}|A(K_{3})|.
\end{equation}

\begin{dfn}[{\cite[p.349]{D}}]
 $\quad\;$ Let $L$ be a CM-field with the maximal real subfield $L^{+}$ and $\alpha\in L^{+}$ such that $L=L^{+}(\sqrt{\alpha})$. 
  We call $L/L^{+}$ $\textit{essentially ramified}$ if there is a prime ideal $\mathfrak{p}$ in $L^{+}$ such that the exact power of $\mathfrak{p}$ dividing the fractional ideal generated by $\alpha$ is odd.
\end{dfn}

\begin{thm}[{\cite[Theorem1]{D}}]\label{essentially ramified}
  Let $L$ be a CM-field with the maximal real subfield $L^{+}$ and $\mathfrak{O}_{L^{+}}$ be the ring of integers of $L^{+}$.\\
  $(\mathrm{i})$\quad If $\;\omega(L)\equiv 2\;\mathrm{mod}\;4$,\;then$\mathrm{:}$\\
  $\quad$ $\mathrm{(1)}$ If $L/L^{+}$ is essentially ramified,\;then $Q(L)=1$.\\
  $\quad$ $\mathrm{(2)}$ If $L/L^{+}$ is not essetially ramified,\;then $L=L^{+}(\sqrt{\alpha}),\alpha\in \mathfrak{O}_{L^{+}}$ such that $(\alpha)\mathfrak{O}_{L^{+}}=\mathfrak{a}^2$,\\where $\mathfrak{a}$ is an integral ideal in $\mathfrak{O}_{L^{+}}$,\;and\\
  $\quad\quad$ $\mathrm{(a)}$ $Q(L)=2$ if $\mathfrak{a}$ is principal,\;and\\
  $\quad\quad$ $\mathrm{(b)}$ $Q(L)=1$ if $\mathfrak{a}$ is not principal.\\
\noindent$(\mathrm{ii})$\quad If $\;\omega(L)\equiv 2^{n} \;\mathrm{mod}\;2^{n+1}$,\;where $n\ge 2$,\;then $L/L^{+}$ is not essetially ramified,\;and$\mathrm{:}$\\
  $\quad$ $\mathrm{(1)}$ If $\pi_{n-2}\mathfrak{O}_{L^{+}}$ is not an ideal square,\;then $Q(L)=1$.\\
  $\quad$ $\mathrm{(2)}$ If $\pi_{n-2}\mathfrak{O}_{L^{+}}=\mathfrak{b}^{2}$ for some integral ideal $\mathfrak{b}$,\;then\\
  $\quad\quad$ $\mathrm{(a)}$ $Q(L)=2$ if $\mathfrak{b}$ is principal,\;and\\
  $\quad\quad$ $\mathrm{(b)}$ $Q(L)=1$ if $\mathfrak{b}$ is not principal.
\end{thm}

\subsection{Kida's formula}

$\quad\;$ For a CM-field $K$ with the maximal real subfield $K^{+}$, $\mathrm{Gal}(K/K^{+})=\langle J \rangle$ where $J$ is the complex conjugation. We define $A(K_{n})^{-}=\{a\in A(K_{n})|Ja=-a\}$. Then, we have an exact sequence\\
\centerline{$0\rightarrow A(K_{n})^{-} \rightarrow A(K_{n}) \stackrel{1+J}{\to} A(K_{n}^{+}) \rightarrow 0$.}
It follows that $X(K_{\infty})^{-}$ is defined and we obtain\\
\centerline{$0\rightarrow X(K_{\infty})^{-} \rightarrow X(K_{\infty}) \stackrel{1+J}{\to} X(K_{\infty}^{+}) \rightarrow 0$.}
$\lambda_{2}(K)$, $\lambda_{2}^{-}(K)$, $\lambda_{2}^{+}(K)$ are also defined and can be characterized as the rank of $X(K_{\infty})$, $X(K_{\infty})^{-}$, $X(K_{\infty}^{+})$ as a $\mathbb{Z}_{2}$-module.

By using Kida's formula\cite{N}, we can compute $\lambda_{2}^{-}(K)$. In particular, when $K/\mathbb{Q}$ is a finite Galois 2-extension, it is given from  (\cite[p.351, section6 $\mathrm{(II)}$]{N}) as follows:
\begin{equation}\label{Kida's formula}
\displaystyle\lambda_{2}^{-}(K)=\delta(K)+[K_{\infty}^{+}:\mathbb{Q}_{\infty}]\cdot\left(-1+\sum_{p\;\text{odd prime}}2^{-3+v_{2}(p^2-1)}\left(1-\frac{2}{e_{p}}+\frac{1}{e_{p}^{+}}\right)\right)
\end{equation}
where $\delta(K)$ is $1$ or $0$ according to whether or not $K_{\infty}$ contains a primitive $4\text{-}th$ root of unity, $e_{p}$ and $e_{p}^{+}$ are ramification indices of a prime number $p$ in $K/\mathbb{Q}$ and $K^{+}/\mathbb{Q}$, respectively, $v_{2}(p^2-1)$ is the exponent of the highest power of $2$ dividing $p^2-1$, and the sum is taken over all odd $p$.

\subsection{Abelian, metacyclic 2-class field tower}

$\quad\;$ We recall the following known results on $2$-class field tower.

\begin{prop}[{\cite[Proposition7]{C}}]\label{abelian 2-class field with 2-rank=2}
  Let $K$ be a number field with $\mathrm{rank}\;A(K)=2$. Then, 
  $G(K)$ is abelian if and only if there is an unramified quadratic extension $L$ of $K$ such that $|A(L)|=\frac{|A(K)|}{2}$.
\end{prop}

\begin{rem}\label{In general case abelian rank}
Even without assuming that $\mathrm{rank}\;A(K)=2$, if $G(K)$ is abelian, any unramified abelian 2-extension $L$ of $K$ satisfies $|A(L)|=\frac{|A(K)|}{[L:K]}$. This implies that $G(L)$ is non-abelian if there is an unramified abelian 2-extension $L$ of $K$ such that $|A(L)|\ge |A(K)|$.
\end{rem}

For a metacyclic pro-2 group $G$, by definition, there is a closed normal subgroup $H$ auch that $H$ and $G/H$ are cyclic. We obtain an exact sequence $1\rightarrow H \rightarrow G \rightarrow G/H \rightarrow 1$. Since $H$ and $G/H$ are cyclic, the maximal abelian quotient group $G^{\mathrm{ab}}$ has $\mathrm{rank}\;G^{\mathrm{ab}}\le2$. Moreover any subgroup of $G$ is metacyclic. 

Let $K$ be a number field and $M$ be an unramified abelian 2-extension of $K$. By maximality of $\mathcal{L}(K)$, $\mathcal{L}(K)=\mathcal{L}(M)$ and $G(M)\subset G(K)$. Thus if $G(K)$ is abelian (resp. metacyclic), $G(M)$ is also abelian (resp. metacyclic).

\section{Lemmas for the proof of main Theorem}

$\quad\;$ Let $D=\ell_{1}\ell_{2}\cdots\ell_{r}\;(\ell=\ell_{1})$ be a positive square-free odd integer where $\ell_{i}$ is a prime number congruent to $1\;\mathrm{mod}\;4$ and write $D=A^{2}+B^{2}$ where $A$ and $B$ are positive integers and $B$ is even. Let $m$ be a positive square-free odd integer relatively prime to $D$. We put $F=\mathbb{Q}(\sqrt{D})$, $k^{\prime}=\mathbb{Q}(\sqrt{-m(D+A\sqrt{D})})$, $k=\mathbb{Q}(\sqrt{-m(D+B\sqrt{D})})$.

\begin{lem}\label{Lemma discriminant}
Let $d_{k}$ and $d_{k^{\prime}}$ be the discriminants of $k$ and $k^{\prime}$, respectively.\\
Then, $d_{k^{\prime}}=2^{6}m^{2}D^{3}$, \\
 $d_{k}=\begin{cases}
      \text{$m^{2}D^{3}$} & \text{if\;`` $m\equiv3\;\mathrm{mod}\;4$ and $D\equiv1\;\mathrm{mod}\;8$" or `` $m\equiv1\;\mathrm{mod}\;4$ and $D\equiv5\;\mathrm{mod}\;8$".}\\
      \text{$2^{4}m^{2}D^{3}$} & \text{if\;`` $m\equiv1\;\mathrm{mod}\;4$ and $D\equiv1\;\mathrm{mod}\;8$" or `` $m\equiv3\;\mathrm{mod}\;4$ and $D\equiv5\;\mathrm{mod}\;8$".}\\
  \end{cases}$
 \end{lem}

\begin{proof}
  By \cite{G}, $d_{k^{\prime}}=2^{6}m^{2}D^{3}$, 
  $d_{k}=\begin{cases}
      \text{$m^{2}D^{3}$ if $-m+B\equiv1\;\mathrm{mod}\;4$.}\\ \text{$2^{4}m^{2}D^{3}$ if $-m+B\equiv3\;\mathrm{mod}\;4$.}\\
  \end{cases}$\\
  Note that $D=A^2+B^2\equiv1+B^2\;\mathrm{mod}\;8$. If $D\equiv1\;\mathrm{mod}\;8$, then we have $B^{2}\equiv0\;\mathrm{mod}\;8$, and hence $B\equiv 0\;\mathrm{mod}\;4$. If $D\equiv5\;\mathrm{mod}\;8$, then it follows from $B^{2}\equiv4\;\mathrm{mod}\;8$ that $B\equiv2\;\mathrm{mod}\;4$.
\end{proof}

$k_{n}=k\mathbb{Q}_{n}=k(\pi_{n})$ is a cyclic extension of degree $2^{n}$ over $k$, which is contained in $k_{\infty}$.

\begin{lem}\label{totally ramified}
 All primes lying above $2$ are totally ramified in $k_{\infty}/k$.
\end{lem}

\begin{proof}
The prime $2$ is unramified in $F/\mathbb{Q}$. $\mathfrak{p}$ denotes a prime ideal of $F$ lying above $2$. Since $\mathrm{Gal}(k/\mathbb{Q})$ is cyclic, $\mathfrak{p}$ are inert or ramified in $k$. If $\mathfrak{p}$ is inert, all primes lying above $2$ are totally ramified in $k_{\infty}/k$. Assume that $\mathfrak{p}$ is ramified in $k/F$. $k_{1}=k(\sqrt{2})$ is a $V_{4}$-extension of $F$ with the three intermediate fields $k$, $k^{\prime}$ and $F_{1}$. Since $\mathfrak{p}$ is ramified in $k$, $k^{\prime}$ and $F_{1}$, all primes of $k$ above $2$ are ramified in $k_{1}$. This shows that $k_{\infty}/k$ is totally ramified at any primes lying above $2$.
\end{proof}

$G(k_{\infty})$ is isomorphic to the inverse limit $\varprojlim G(k_{n})$ with respect to the restriction mappings. By Lemma \ref{totally ramified}, the restriction mappings $\phi_{n}\large{:}\;G(k_{\infty})\rightarrow G(k_{n})$ are surjective for $n\ge0$, and therefore if $G(k_{\infty})$ is abelian (resp. metacyclic), then $G(k_{n})$ is also abelian (resp. metacyclic).

\begin{lem}\label{abelian 2-class field tower rank}
  $(1)$ If $G(k_{\infty})$ is abelian, $\mathrm{rank}\;A(k_{n}) \le \frac{1}{2}(1+\sqrt{1+2^{n+4}})\;(n\ge0)$.
  In particular, $\mathrm{rank}\;A(k)\le2$, $\mathrm{rank}\;A(k_{1})\le3$.\\
  $(2)$ If $G(k_{\infty})$ is metacyclic, $\mathrm{rank}\;A(k_{n})\le2\;(n\ge0)$.
\end{lem}

\begin{proof}
 For $(1)$, $\mathrm{rank}\;A(k_{n}) \le \frac{1}{2}(1+\sqrt{1+8\cdot \mathrm{rank}\;E_{k_{n}}/E_{k_{n}}^{2}})=\frac{1}{2}(1+\sqrt{1+2^{n+4}})$ by \cite[Proposition4]{C}. $(2)$ follows from the properties of metacyclic pro-2 group. 
\end{proof}

By Lemma \ref{abelian 2-class field tower rank}, we obtain an upper bound for the $\mathrm{rank}\;A(k_{n})$ when $G(k_{n})$ is abelian or metacyclic. On the other hand, it is known that there is an inequality giving a lower bound for $\mathrm{ank}\;A(L)$ in terms of $\mathrm{rank}\;A(K)$ in a quadratic extension $L/K$.

\begin{prop}[{\cite[Lemma1]{P},\cite[p.231, Theorem4]{Q}}]\label{2-rank of ideal class group}
  Let $L/K$ be a quadratic extension of number fields. Then, \\
  \centerline{$\mathrm{rank}\;A(L) \ge t-1-\mathrm{rank}\;E_{K}/E_{K}\cap N_{L/K}L^{\times}$.}
  If $A(K)$ is trivial, then inequality becomes an equality.
  Here, $t$ is the number of all primes $($finite, infinite$)$ of $K$ that ramify in $L$, $L^{\times}=L\setminus\{0\}$, and $N_{L/K}$ is the norm map from $L$ to $K$.
\end{prop}

Finally, we recall the following lemma. 

\begin{lem}\label{unramified quadratic extension}
 Let $L/K$ be a quadratic extension of number fields and $\mu\in K$ be relatively prime to $2$ such that $L=K(\sqrt{\mu})$. The extension $L/K$ is unramified at all finite primes if and only if $\mu$ satisfies the following properties:\\
 $(1)$ The principal fractional ideal generated by $\mu$ is a square of a fractional ideal of $K$.\\
 $(2)$ There exists $\xi\in K$ such that $\mu\equiv\xi^{2}\;\mathrm{mod}\;4$.
\end{lem}
 \begin{proof}
    From Kummer theory, $(1)$ holds. For $(2)$, see \cite[Exercise 9.3(b)]{U}.
 \end{proof}

\section{Proof of main theorem for case 1 $D=\ell_{1}\ell_{2}\cdots\ell_{r}\;(r\ge2)$}

$\quad\;$ The prime $2$ and all primes dividing $m$ are unramified in $F/\mathbb{Q}$ and ramified in $k/F$. All primes dividing $D$ are totally ramified in $k/\mathbb{Q}$.

\begin{proof}[Proof of main theorem for case1 $D=\ell_{1}\ell_{2}\cdots\ell_{r}\;(r\ge2)$]
By Genus theory, $F(\sqrt{\ell_{1}})/F$ is an unramified extension, and hence $k(\sqrt{\ell_{1}})/k$ is also unramified extension. $k(\sqrt{\ell_{1}})$ is a CM-field with the maximal real subfield $F(\sqrt{\ell_{1}})=\mathbb{Q}(\sqrt{\ell_{1}},\sqrt{\ell_{2}\cdots\ell_{r}})$. Put $s_{i}=v_{2}(\ell_{i}-1)\;(1\le i \le r)$. From Kida's formula (\ref{Kida's formula}), 
\begin{align*}
\displaystyle\lambda_{2}^{-}(k)&=-2+\sum_{1\le i \le r}2^{s_{i}-1}+\sum_{p\mid m}2^{-2+v_{2}(p^2-1)},\\
\displaystyle\lambda_{2}^{-}(k(\sqrt{\ell_{1}}))&=2\left(-2+\sum_{1\le i \le r}2^{s_{i}-1}\right)+\sum_{p\mid m}2^{-2+v_{2}(p^2-1)}.
\end{align*}

If $G(k_{\infty})$ is metacyclic, then $G(k_{\infty}(\sqrt{\ell_{1}}))$ is also metacyclic. Thus, $\mathrm{rank}\;X(k_{\infty}(\sqrt{\ell_{1}}))\le2$.
However, $\lambda_{2}^{-}(k(\sqrt{\ell_{1}}))>2$ from $r\ge2$. This implies that there is no $m$ such that $G(k_{\infty})$ is metacyclic.

Consider that $G(k_{\infty})$ is abelian. Then, $G(k_{\infty})=X(k_{\infty})$ holds and $G(k_{\infty}(\sqrt{\ell_{1}}))=\allowbreak X(k_{\infty}\allowbreak(\sqrt{\ell_{1}}))$ is a $\mathbb{Z}_{2}$-submodule of $X(k_{\infty})$. For $n\gg0$, the number of all primes that ramify in $F_{n}/\mathbb{Q}_{n}$ is $\sum_{1\le i \le r}2^{s_{i}-2}$ by \cite[Lemma 2]{K}. Using Proposition \ref{2-rank of ideal class group} and the fact that $A(\mathbb{Q}_{n})$ is trivial for $n\ge0$ (cf. \cite[Theorem 1(a)]{K}), $\mathrm{rank}\;A(F_{n})=\sum_{1 \le i \le r}2^{s_{i}-2}-1-\mathrm{rank}\;E_{F_{n}}/E_{F_{n}}\cap N_{F_{n}/\mathbb{Q}_{n}}F_{n}^{\times}\le\sum_{1 \le i \le r}2^{s_{i}-2}-1$. We obtain $\mathrm{rank}\;X(F_{\infty})\le\sum_{1 \le i \le r}2^{s_{i}-2}-1$ and $\lambda_{2}(k)=\lambda_{2}^{-}(k)+\lambda_{2}^{+}(k) \allowbreak\le\lambda_{2}^{-}(k)+\mathrm{rank}\;X(F_{\infty})=-3+3\sum_{1 \le i \le r}2^{s_{i}-2}+\sum_{p\mid m}2^{-2+v_{2}(p^2-1)}$. Since $\lambda_{2}^{-}(k(\sqrt{\ell_{1}}))>\lambda_{2}(k)$, $X(k_{\infty}(\sqrt{\ell_{1}}))$ is not $\mathbb{Z}_{2}$-submodule of $X(k_{\infty})$. Hence, there is no $m$ such that $G(k_{\infty})$ is abelian.
\end{proof}

\section{Proof of main theorem for case 2 $D=\ell\;(r=1)$}

$\quad\;$ Let $\ell=A^{2}+B^{2}$ be a prime number congruent to $1\;\mathrm{mod}\;4$ such that $A>0$, $B>0$ and $B$ is even, and $m$ be a positive square-free odd integer relatively prime to $\ell$. Put $k=\mathbb{Q}(\sqrt{-m(\ell+B\sqrt{\ell})})$. We denote by $\epsilon_{\ell}$ the fundamental unit of $F=\mathbb{Q}(\sqrt{\ell})$. By $N_{F/\mathbb{Q}}(\epsilon_{\ell})=-1$, we may choose $\epsilon_{\ell}>0$. Since $A(F)$ is trivial, by \cite[Theorem 1]{I}, $k$ has a relative integral basis over $F$. By \cite[Lemma 2]{H}, this is equivalent to $k$ having a representation of the form $k=\mathbb{Q}(\sqrt{-m\epsilon_{\ell}\sqrt{\ell}})$.

\begin{rem}
In the case $k^{\prime}=\mathbb{Q}(\sqrt{-m(\ell+A\sqrt\ell)})$, we have $k^{\prime}=\mathbb{Q}(\sqrt{-2m\epsilon_{\ell}\sqrt{\ell}})$.
\end{rem}

\subsection{$\ell\equiv 1\;\mathrm{mod}\;8$}

$\quad\;$ Suppose that $\ell\equiv1\;\mathrm{mod}\;8$.
The prime $2$ splits in $F/\mathbb{Q}$. It follows from Lemma \ref{Lemma discriminant} that two primes above $2$ of $F$ are ramified (resp. unramified) if $m$ is congruent to $1$ (resp. $3$) $\mathrm{mod}\;4$.

$t_{n}$ denotes the number of all finite primes of $F_{n}$ which ramify in $k_{n}$.

\begin{lem}\label{rank Inequality 1 mod 8}
  $\mathrm{rank}\;A(k)=t_{0}-1,\; \mathrm{rank}\;A(k_{n}) \ge t_{n}-1\;(n\ge 1)$.
\end{lem}

\begin{proof}
Applying Proposition \ref{2-rank of ideal class group} to a quadratic extension $k_{n}/F_{n}$, $\mathrm{rank}\;A(k_{n})\ge t_{n}+2^{n+1}-1-\mathrm{rank}\;E_{F_{n}}/E_{F_{n}}\cap N_{k_{n}/F_{n}}k_{n}^{\times}$ for $n\ge0$. Note that although $A(F)=0$, $A(F_{n})$ does not always hold for $n\ge1$. 
For $n=0$, we consider $E_{F}/E_{F}\cap N_{k/F}k^{\times}$. By the Hasse norm theorem, a nonzero element of $F$ is a norm of $k$ if and only if it is a local norm at every prime of $F$, so $\epsilon\in E_{F}$ with a norm of $k$ must be totally positive. Since neither $-1$ nor $\epsilon_{\ell}$ generating $E_{F}$ is totally positive, $E_{F}\cap N_{k/F}k^{\times}$ is trivial. Therefore we have $\mathrm{rank}\;A(k)=t_{0}-1$. For $n\ge1$, we obtain $\mathrm{rank}\;A(k_{n}) \ge t_{n}-1$, because the unit group of $F_{n}$ is isomorphic to $\mathbb{Z}/2\mathbb{Z}\oplus\mathbb{Z}^{2^{n+1}-1}$. 
\end{proof}

\begin{prop}\label{non abelian type 1 mod 8}
If one of the following conditions holds, $G(k_{\infty})$ is neither abelian nor metacyclic. \\
  $(1)$ $m=1$. \\
  $(2)$ $m=p$ such that $p$ is a prime number congruent to $1\;\mathrm{mod}\;4$. \\
  $(3)$ $m=q$ such that $q$ is a prime number congruent to $3\;\mathrm{mod}\;4$.
\end{prop}

\begin{proof}
Assume that (1) holds. $t_{0}=3$, $t_{1}=4$ since $d_{k}=2^{4}\ell^{3}$ and $\ell$ splits in $\mathbb{Q}_{1}/\mathbb{Q}$. By Lemma \ref{rank Inequality 1 mod 8}, we have $\mathrm{rank}\;A(k)=2$ and $\mathrm{rank}\;A(k_{1})\ge3$. This implies that $G(k_{\infty})$ is not metacyclic. To show that $G(k_{\infty})$ is not abelian, we prove that $k(\sqrt{-1})/k$ is an unramified extension and $|A(k(\sqrt{-1}))|\ge|A(k)|$. Lemma \ref{unramified quadratic extension} (2) follows from  $\left(\sqrt{-(\ell+B\sqrt{\ell})}\right)^{2}=-(\ell+B\sqrt{\ell})\equiv -(1+0\cdot\sqrt{\ell})=-1\;\mathrm{mod}\;4$. Thus, $k(\sqrt{-1})/k$ is unramified. We consider a $V_{4}$-extension of CM-field $k(\sqrt{-1})/F$ with quadratic subfields $k$, $F(\sqrt{-1})$ and $k^{\ast}=\mathbb{Q}(\sqrt{\epsilon_{\ell}\sqrt{\ell}})$. Then $\omega_{2}(k)=2$, $\omega_{2}(k(\sqrt{-1}))=\omega_{2}(F(\sqrt{-1}))=4$. 
Since the ideal of $F$ generated by $\sqrt{\ell}$ is a prime ideal, the extension $k/F$ is essentially ramified and so $Q(k)=1$ by Theorem \ref{essentially ramified} $\mathrm{(i)}(1)$. Since the ideals generated by $\pi_{0}=2$ in $F$ and $k^{\ast}$, respectively are not squares, by Theorem \ref{essentially ramified} $\mathrm{(ii)}(1)$, $Q(k(\sqrt{-1}))=Q(F(\sqrt{-1}))=1$. Applying (\ref{CM field class number formula}) to $k(\sqrt{-1})/F$, we have \\
\centerline{$\displaystyle|A(k(\sqrt{-1}))|=\frac{1}{2}|A(k)||A(F(\sqrt{-1}))||A(k^{\ast})|$.}
Both the finite places above $2$ and the infinite places of $F$ is ramified in $F(\sqrt{-1})$. Then $\mathrm{rank}\;A(F(\sqrt{-1}))=4-1-\mathrm{rank}\;E_{F}/E_{F}\cap N_{F(\sqrt{-1})/F}F(\sqrt{-1})^{\times}=1$, i.e. $|A(F(\sqrt{-1}))|\ge2$. We obtain $|A(k(\sqrt{-1}))|\ge|A(k)|$, and hence $G(k_{\infty})$ is not abelian.

If $m$ satisfies (2), then $t_{0}\ge4$ and $\mathrm{rank}\;A(k)\ge3$ by $d_{k}=2^{4}p^{2}\ell^{3}$. Thus, $G(k_{\infty})$ is neither abelian nor metacyclic.

Assume that (3) holds. Since $\ell$ and $q$ split in $F_{1}/\mathbb{Q}$, $t_{1}\ge4$ and $\mathrm{rank}\;A(k_{1})\ge3$. Hence $G(k_{\infty})$ is not metacyclic. For the abelian case, we prove that $k_{1}(\sqrt{-q})/k_{1}$ is an unramified extension and $|A(k_{1}(\sqrt{-1}))|\ge|A(k_{1})|$. The ideal of $k$ generated by $q$ is a square and $\left(\sqrt{-q(\ell+B\sqrt{\ell})}\right)^{2}\equiv-q\;\mathrm{mod}\;4$. By Lemmma \ref{unramified quadratic extension}, The extension $k(\sqrt{-q})/k$ is unramified and $k_{1}(\sqrt{-q})/k_{1}$ is also unramified. We applying (\ref{CM field class number formula}) to $k_{1}(\sqrt{-1})/F_{1}$. In the same way as in (1), $Q(k_{1}(\sqrt{-q}))=Q(k_{1})=Q(F_{1}(\sqrt{-q}))=1$, $\omega_{2}(k_{1}(\sqrt{-q}))=\omega_{2}(k_{1})=\omega_{2}(F_{1}(\sqrt{-q}))=2$. We obtain $|A(k_{1}(\sqrt{-q}))|=\frac{1}{2}\frac{1}{|A(F_{1})|^{2}}|A(k_{1})||A(F_{1}(\sqrt{-q}))||A(k_{1}^{\ast})|$ where $k^{\ast}=\mathbb{Q}(\sqrt{\epsilon_{\ell}\sqrt{\ell}})$. Here, applying (\ref{CM field class number formula}) to $F_{1}(\sqrt{-q})/F$, it follows that $|A(F_{1}(\sqrt{-q}))|=\frac{1}{2}|A(F(\sqrt{-q}))||A(F(\sqrt{-2q}))||A(F_{1})|$. To summarize, $|A(k_{1}(\sqrt{-q}))|=\frac{1}{4}\frac{1}{|A(F_{1})|}|A(k_{1})||A(F(\sqrt{-q}))||A(F(\sqrt{-2q}))||A(k_{1}^{\ast})|$. $|A(F_{1})|$ divides $|A(k_{1}^{\ast})|$ since a prime lying above $\ell$ is ramified in $k_{1}^{\ast}/F_{1}$. Thus, it remains to show $|A(F(\sqrt{-2q}))|\ge4$. Since the finite places above $2$ and $q$, respectively, and the infinite places of $F$ are ramified in $F(\sqrt{-2q})$, we have $\mathrm{rank}\;A(F(\sqrt{-2q}))\ge2$, i.e. $|A(F(\sqrt{-2q}))|\ge4$. Therefore $G(k_{\infty})$ is not abelian.
\end{proof}

\begin{proof}[Proof of main theorem case $2$ $\mathrm{(1)}$]
By Lemma \ref{abelian 2-class field tower rank} and Lemma \ref{rank Inequality 1 mod 8}, if $G(k_{\infty})$ is abelian, $t_{0}\le3$, $t_{1}\le4$ and if $G(k_{\infty})$ is metacyclic, we have $t_{n}\le3$ for each integer $n\ge0$. Since all the primes dividing $m$, which are unramified in $F/\mathbb{Q}$ split, if $m$ has at least two distinct prime divisors, then $t_{1}\ge6$. Hence, the number of prime divisors of $m$ is at most one. It follows from Proposition \ref{non abelian type 1 mod 8} that there is no $m$ such that $G(k_{\infty})$ is abelian or metacyclic.
\end{proof}

\subsection{$\ell\equiv 5\;\mathrm{mod}\;8$}

$\quad\;$ Suppose that $\ell\equiv5\;\mathrm{mod}\;8$. The prime $2$ inert in $F/\mathbb{Q}$. It follows from Lemma \ref{Lemma discriminant} that two primes above $2$ of $F$ are unramified (resp. ramified) if $m$ is congruent to $1$ (resp. $3$) $\mathrm{mod}\;4$.

\begin{lem}[{\cite[p.15, section3.5]{V}}]\label{unit group real biquadratic field}
Let $K$ be a real biquadratic field with quadratic subfields $F_{1}$, $F_{2}$, $F_{3}$ and corresponding fundamental units $\epsilon_{1}$, $\epsilon_{2}$, $\epsilon_{3}$. We denote by $E_{K}^{+}$ the subgroup of $E_{K}$ consisting of all totally positive elements and by $E_{K}^{2}$ the subgroup of $E_{K}$ consisting of all square elements in $K$. Suppose $N_{F_{i}/\mathbb{Q}}(\epsilon_{i})=-1$ for every $1\le i \le 3$. If $\eta=\sqrt{\epsilon_{1}\epsilon_{2}\epsilon_{3}}\in K$, then a system of fundamental units of $K$ is given by $\epsilon_{1},\epsilon_{2},\eta$. Further, $E_{K}^{+}=E_{K}^{2}$.
\end{lem}

\begin{lem}\label{rank Inequality 5 mod 8}
  $\mathrm{rank}\;A(k)=t_{0}-1$, $\mathrm{rank}\;A(k_{1})=t_{1}-1$, $\mathrm{rank}\;A(k_{n})\ge t_{n}-1\;(n\ge2)$.
\end{lem}

\begin{proof}
We apply Proposition \ref{2-rank of ideal class group} to $k_{n}/F_{n}$, and the equality holds for $n\ge0$ because $A(F_{n})$ is trivial (cf. \cite[p.438, section2]{F}). $\mathrm{rank}\;A(k)=t_{0}-1$ and $\mathrm{rank}\;A(k_{n})\ge t_{n}-1\;(n\ge2)$ can be proved in the same ways as Lemma \ref{rank Inequality 1 mod 8}. We consider the case $n=1$. $F_{1}=\mathbb{Q}(\sqrt{2},\sqrt{\ell})$ is a real biquadratic field with quadratic subfield $\mathbb{Q}(\sqrt{2})$, $F=\mathbb{Q}(\sqrt{\ell})$, $\mathbb{Q}(\sqrt{2\ell})$. It is known that $N_{\mathbb{Q}(\sqrt{2})/\mathbb{Q}}(\epsilon_{2})=N_{\mathbb{Q}(\sqrt{\ell})/\mathbb{Q}}(\epsilon_{\ell})=-1$ and $|A(\mathbb{Q}(\sqrt{2}))|=|A(F)|=1$. By R\'{e}dei-Reichardt theorem (cf. \cite{DD}\cite{EE}), we can see that $N_{\mathbb{Q}(\sqrt{2\ell})/\mathbb{Q}}(\epsilon_{2\ell})=-1$ and $|A(\mathbb{Q}(\sqrt{2\ell}))|=2$. It follows from \cite{M} that a system of fundamental units of $F_{1}$ is $\{\epsilon_{2}, \epsilon_{\ell}, \epsilon_{2\ell}\}$ or $\{\epsilon_{2}, \epsilon_{\ell}, \eta\}$ where $\eta=\sqrt{\epsilon_{2}\epsilon_{\ell}\epsilon_{2\ell}}$. Applying Kuroda's class number formula (cf. \cite[p.247, section1]{J}) to $F_{1}/\mathbb{Q}$, we obtain
$|A(F_{1})|=\frac{1}{4}q(F_{1})|A(\mathbb{Q}(\sqrt{2}))||A(\mathbb{Q}(\sqrt{\ell}))||A(\mathbb{Q}(\sqrt{2\ell}))|$ where $q(F_{1})=|E_{F_{1}}/\langle-1,\epsilon_{2},\epsilon_{\ell},\epsilon_{2\ell}\rangle|$. Therefore $q(F_{1})=2$, i.e. $\eta\in F_{1}$. By Lemma \ref{unit group real biquadratic field}, $E_{F_{1}}^{+}=E_{F_{1}}^{2}$ holds. We get $\mathrm{rank}\;E_{F_{1}}/E_{F_{1}}\cap N_{k_{1}/F_{1}}k_{1}^{\times}=4$ because $E_{F_{1}}^{+}\supset E_{F_{1}}\cap N_{k_{1}/F_{1}}k_{1}^{\times}\supset E_{F_{1}}^{2}$. Consequently, $\mathrm{rank}\;A(k_{1})=t_{1}+4-1-4=t_{1}-1$.
\end{proof}

As the proof in case $\ell\equiv5\;\mathrm{mod}\;8$ is longer than that in case $\ell\equiv1\;\mathrm{mod}\;8$, we give separate proofs for abelian and metacyclic.

\subsubsection{Abelian cases}

\begin{prop}\label{non abelian1 type 5 mod 8}
  Let $p$ be a prime number congruent to $1\;\mathrm{mod}\;4$ and relatively prime to $\ell$. If one of the following conditions holds, $G(k_{\infty})$ is not abelian. \\
  $(1)$ $m=p\equiv1\;\mathrm{mod}\;8$, $\displaystyle\Big(\frac{p}{\ell}\Big)=1$.\\
  $(2)$ $m=p\equiv1\;\mathrm{mod}\;8$, $\displaystyle\Big(\frac{p}{\ell}\Big)=-1$.\\
  $(3)$ $m=p\equiv5\;\mathrm{mod}\;8$, $\displaystyle\Big(\frac{p}{\ell}\Big)=1$, $\displaystyle\Big(\frac{p}{\ell}\Big)_{4}\Big(\frac{\ell}{p}\Big)_{4}=1$.\\
  $(4)$ $m=p\equiv5\;\mathrm{mod}\;8$, $\displaystyle\Big(\frac{p}{\ell}\Big)=-1$, $|X(\mathbb{Q}_{\infty}(\sqrt{\ell},\sqrt{p}))|\ne1$.
\end{prop}

\begin{proof}
$k_{n}(\sqrt{p})/k_{n}$ is an unramified quadratic extension and $k_{n}(\sqrt{p})/F_{n}$ is a $V_{4}$-extension of CM-fields with quadratic subfields $k_{n}$, $k_{n}^{\ast}=\mathbb{Q}_{n}(\sqrt{-\epsilon_{\ell}\sqrt{\ell}})$, $F_{n}(\sqrt{p})$. Three extensions $k_{n}(\sqrt{p})/F_{n}(\sqrt{p})$, $k_{n}/F_{n}$ and $k_{n}^{\ast}/F_{n}$ are essentially ramified, and so $Q(k_{n}(\sqrt{p}))=Q(k_{n})=Q(k_{n}^{\ast})=1$. Clearly, $\omega(k_{n}(\sqrt{p}))=\omega(k_{n})=\omega(k_{n}^{\ast})=2$. By $A(F_{n})=0\;(n\ge0)$, 
\begin{equation}\label{unramified quadratic class number formula}
\displaystyle|A(k_{n}(\sqrt{p}))|=\frac{1}{2}|A(k_{n})||A(F_{n}(\sqrt{p}))|\;(n\ge0).
\end{equation}

If $m$ satisfies (1), then $t_{1}=5$, i.e. $\mathrm{rank}\;A(k_{1})=4$, and hence $G(k_{\infty})$ is not abelian.

If $m$ satisfies (3), then $|A(F(\sqrt{p}))|\ne1$ by \cite[Lemma 1.3(5)]{E}. This implies that $G(k_{\infty})$ is not abelian.

Assume that (4) holds. By assumption that $|X(\mathbb{Q}_{\infty}(\sqrt{\ell},\sqrt{p}))|\ne1$, there exists a positive integer $n$ satisfying $|A(F_{n}(\sqrt{p}))|\ne1$. Thus $G(k_{\infty})$ is not abelian.

Assume that $m$ satisfies (2). Although $|A(F(\sqrt{p}))|=1$ by \cite[Lemma 1.3(5)]{E}, $|A(F_{1}(\sqrt{p}))|\allowbreak=1$ does not necessarily hold. If $|A(F_{1}(\sqrt{p}))|=1$ holds, then $|A(k_{n}(\sqrt{p}))|=\frac{1}{2}|A(k_{n})|\;(n\ge0)$ by $|A(F_{n}(\sqrt{p}))|=1\;(n\ge0)$. Hence we consider another unramified extension of $k_{n}$. Since $2$ splits in $\mathbb{Q}_{1}/\mathbb{Q}$ and the class number of $\mathbb{Q}_{1}$ is $1$, there are integers $x$ and $y$ such that $p=x^2-2y^2$.

\begin{lem}\label{pi unramified extension}
  $x$, $y$ can be chosen such that $x\equiv1$, $y\equiv0\;\mathrm{mod}\;4$.
\end{lem}

\begin{proof}
Since $x$ is odd, we can choose the signs so that $x\equiv1\;\mathrm{mod}\;4$. From $1\equiv p=x^2-2y^2\equiv 1-2y^2\;\mathrm{mod}\;8$, $y$ is even. Suppose that $y\equiv2\;\mathrm{mod}\;4$. For $\epsilon_{2}=1+\sqrt{2}$, we have $p=\epsilon_{2}^{2}(x+y\sqrt{2})\cdot\epsilon_{2}^{-2}(x-y\sqrt{2})$. From $\epsilon_{2}^{2}=(3x+4y)+(2x+3y)\sqrt{2}$ and $x\equiv\pm1\;\mathrm{mod}\;4$, $2x+3y\equiv2+3\cdot2\equiv0\;\mathrm{mod}\;4$.
\end{proof}

Put $p=z_{1}z_{2}$, $z_{1}=x-y\sqrt{2}$ and $z_{2}=x+y\sqrt{2}$ with $x\equiv1,\;y\equiv0\;\mathrm{mod}\;4$. We consider an unramified quadratic extension $k_{2}(\sqrt
 {z_{1}})/k_{2}$. In fact, the ideal of $k_{2}$ generated by $z_{1}$ ia a square and $z_{1}=x-y\sqrt{2}\equiv1+0\cdot\sqrt{2}=1\;\mathrm{mod}\;4$ and hence by Lemma \ref{unramified quadratic extension}, $k_{2}(\sqrt{z_{1}})/k_{2}$ is unramified. Note that $k_{2}(\sqrt{z_{1}})$ is a CM-field and its maximal real subfield is $F_{2}(\sqrt{z_{1}})$ if $z_{1}>0$ and $F_{2}(\sqrt{-z_{2}\epsilon_{\ell}\sqrt{\ell}})$ if $z_{1}<0$. Therefore $k_{2}(\sqrt{z_{1}})=F_{2}(\sqrt{z_{1}},\sqrt{-z_{2}\epsilon_{\ell}\sqrt{\ell}})/F_{2}$ is a $V_{4}$-extension of CM-fields with quadratic subfields $k_{2}$, $F_{2}(\sqrt{-z_{2}\epsilon_{\ell}\sqrt{\ell}})$ and $F_{2}(\sqrt{z_{1}})$.

In the case of $z_{1}>0$, $k_{2}$ and $F_{2}(\sqrt{-z_{2}\epsilon_{\ell}\sqrt{\ell}})$ are CM-fields. By (\ref{CM field class number formula}),
$|A(k_{2}(\sqrt{z_{1}}))|=\frac{1}{2}|A(k_{2})||A(F_{2}(\sqrt{-z_{2}\epsilon_{\ell}\sqrt{\ell}}))||A(F_{2}(\sqrt{z_{1}}))|$.
Since the primes dividing the ideal of $k_{2}$ generated by $z_{1}$ are inert and split in $F_{2}/\mathbb{Q}_{1}=\mathbb{Q}(\sqrt{2})$, the number of the primes above $z_{1}$ (resp. $\ell$, infinite) that ramify in $F_{2}(\sqrt{-z_{2}\epsilon_{\ell}\sqrt{\ell}})/F_{2}$ are equal to $2$ (resp. $1$, $8$). Therefore, we have $\mathrm{rank}\;A(F_{2}(\sqrt{-z_{2}\epsilon_{\ell}\sqrt{\ell}}))=11-1-\mathrm{rank}\;E_{F_{2}}/E_{F_{2}}\cap N_{F_{2}(\sqrt{-z_{2}\epsilon_{\ell}\sqrt{\ell}})/F_{2}}F_{2}(\sqrt{-z_{2}\epsilon_{\ell}\sqrt{\ell}})^{\times}\ge 11-1-8 \ge 2$.
This implies that $G(k_{\infty})$ is not abelian. 
 In the case of $z_{1}<0$, $k_{2}$ and $F_{2}(\sqrt{z_{1}})$ are CM-fields. Using (\ref{CM field class number formula}), $|A(k_{2}(\sqrt{z_{1}}))|=\frac{1}{2}|A(k_{2})||A(F_{2}(\sqrt{z_{1}}))||A(F_{2}(\sqrt{-z_{2}\epsilon_{\ell}\sqrt{\ell}}))|$. Arguing as above in $F_{2}(\sqrt{z_{1}})/F_{2}$, we obtain $\mathrm{rank}\;A(F_{2}(\sqrt{z_{1}}))=10-1-\mathrm{rank}\;E_{F_{2}}/E_{F_{2}}\cap N_{F_{2}(\sqrt{z_{1}})/F_{2}}F_{2}(\sqrt{z_{1}})^{\times}\ge 10-1-8 \ge 1$. Therefore, $G(k_{\infty})$ is not abelian.

\end{proof}

\begin{rem}
  By computations using Magma under assumption GRH, we give some examples satisfying (2). For $(\ell,p)=(13,41)$, we have $z_{1}=13-8\sqrt{2}>0$, $A(k_{2})\cong(\mathbb{Z}/2\mathbb{Z})^{\oplus4}$, $A(k_{2}(\sqrt{z_{1}}))\cong(\mathbb{Z}/2\mathbb{Z})^{\oplus5}$ and $A(F_{2}(\sqrt{-z_{2}\epsilon_{\ell}\sqrt{\ell}}))\cong(\mathbb{Z}/2\mathbb{Z})^{\oplus3}$. For $(\ell,p)=(5,97)$, $z_{1}=-15-8\sqrt{2}<0$, $A(k_{2})\cong(\mathbb{Z}/2\mathbb{Z})^{\oplus4}$, $A(k_{2}(\sqrt{z_{1}}))\cong(\mathbb{Z}/2\mathbb{Z})^{\oplus2}\oplus\mathbb{Z}/16\mathbb{Z}$ and $A(F_{2}(\sqrt{z_{1}}))\cong\mathbb{Z}/8\mathbb{Z}$.
\end{rem}

\begin{prop}\label{non abelian2 type 5 mod 8}
  If $m=q$ such that $q$ is a prime number congruent to $3\;\mathrm{mod}\;4$, $G(k_{\infty})$ is not abelian. 
\end{prop}

\begin{proof}
From $\left(\sqrt{-q(\ell+B\sqrt{\ell})}\right)^{2}=-q(\ell+B\sqrt{\ell})=-q(\ell-B+2B\frac{1+\sqrt{\ell}}{2})\equiv-q(\ell-B)\equiv q\equiv-1\;\mathrm{mod}\;4$, $k(\sqrt{-1})$ and $k(\sqrt{q})$ are unramified extensions of $k$, and hence $k(\sqrt{-1},\sqrt{q})/k$ is an unramified. By Kida's formula (\ref{Kida's formula}), we obtain $\lambda_{2}^{-}(k)=2^{-2+v_{2}(q^{2}-1)}$ and $\lambda_{2}^{-}(k(\sqrt{-1},\sqrt{q}))=2^{-1+v_{2}(q^{2}-1)}-1$. Then $\lambda_{2}^{-}(k(\sqrt{-1},\sqrt{q}))>\lambda_{2}^{-}(k)$. Since $X(k_{\infty}^{+})$ is trivial, $X(k_{\infty}(\sqrt{-1},\sqrt{q}))$ is not $\mathbb{Z}_{2}$-submodule of $X(k_{\infty})$. Therefore $G(k_{\infty})$ is nonabelian.

\end{proof}

\begin{proof}[Proof of main theorem case $2$ $\mathrm{(2)}$ abelian cases]
(Only-if part)
Assume that $G(k_{\infty})$ is abelian. By Lemma \ref{abelian 2-class field tower rank} (1) and Lemma \ref{rank Inequality 1 mod 8}, we have $t_{0}\le3$, $t_{1}\le4$. The prime numbers dividing $m$ split in $F_{1}/\mathbb{Q}$. If $m$ has at least two distinct prime factors, then $t_{1}\ge5$. Therefore the number of prime divisors of $m$ is at most one. Note that $m$ is odd and relatively prime to $\ell$. If $m$ is a prime number $p$, then $m$ satisfies $\mathrm{(ii)}(a)$ or $\mathrm{(ii)}(b)$ by Proposition \ref{non abelian1 type 5 mod 8} and Proposition \ref{non abelian2 type 5 mod 8}.

\vskip\baselineskip

\noindent(if part) 
If $m=1$, then $t_{0}=t_{1}=1$ and $\mathrm{rank}\;A(k_{n})=0\;(n\ge0)$. Therefore $G(k_{\infty})=0$.

Assume that $\mathrm{(ii)}(a)$ holds. By $t_{n}=3\;(n\ge0)$, $\mathrm{rank}\;A(k_{n})=2\;(n\ge0)$. It follows from (\ref{unramified quadratic class number formula}) that $\displaystyle|A(k_{n}(\sqrt{p}))|=\frac{1}{2}|A(k_{n})||A(F_{n}(\sqrt{p}))|\;(n\ge0)$. 

We prove $A(F_{n}(\sqrt{p}))=0\;(n\ge 0)$. All primes lying above $2$ are totally ramified in $F_{\infty}(\sqrt{p})/F(\sqrt{p})$. By \cite[Lemma 2.3(2)]{E}, $\mathrm{rank}\;F_{n}(\sqrt{p})=0\;(n\ge0) \iff \mathrm{rank}\;F(\sqrt{p})=\mathrm{rank}\;F_{1}(\sqrt{p})=0$. It is enough to show that $\mathrm{rank}\;F(\sqrt{p})=\mathrm{rank}\;F_{1}(\sqrt{p})=0$. We have \\
\centerline{$\mathrm{rank}\;A(F_{n}(\sqrt{p}))=1-\mathrm{rank}\;E_{F_{n}}/E_{F_{n}}\cap N_{F_{n}(\sqrt{p})/F_{n}} F_{n}(\sqrt{p})^{\times}$}
because Only the primes above $p$ ramify in $F_{n}(\sqrt{p})/F_{n}$. In other words, we only need to find one unit which is not a norm for each of $n=0$ and $n=1$. Furthermore, by the Hasse norm theorem, this reduces to examining a norm for a prime lying above $p$.

We denote by $\mathfrak{p}$ and $\mathfrak{P}$ a prime ideal of $F$ and $F_{1}$ dividing $p$, respectively. We use the quadratic norm residue symbol $\left(\frac{\ast,\ast}{\mathfrak{p}}\right)$ (cf.\;\cite[p.333]{CC}). In the extension $F(\sqrt{p})/F$, $\epsilon\in E_{F}$ is not a local norm at $\mathfrak{p}$ if and only if $\left(\frac{\epsilon,p}{\mathfrak{p}}\right)=-1$. The same holds for $F_{1}$ and $\mathfrak{P}$.

By \cite[p.160, Proposition 5.8]{W}, $\displaystyle\left(\frac{\epsilon_{\ell},p}{\mathfrak{p}}\right)=\Big(\frac{p}{\ell}\Big)_{4}\Big(\frac{\ell}{p}\Big)_{4}=-1$ and hence $\mathrm{rank}\;A(F(\sqrt{p}))=0$.
For $F_{1}$, $\eta=\sqrt{\epsilon_{2}\epsilon_{\ell}\epsilon_{2\ell}}\in E_{F_{1}}$ is not a norm. Indeed, since $\mathfrak{p}$ is inert in $F_{1}/F$, we obtain $\displaystyle\Big(\frac{\eta,p}{\mathfrak{P}}\Big)=\Big(\frac{N_{F_{1}/F}(\eta),p}{\mathfrak{p}}\Big)=\Big(\frac{\pm \epsilon_{\ell},p}{\mathfrak{p}}\Big)=\Big(\frac{\epsilon_{\ell},p}{\mathfrak{p}}\Big)=\Big(\frac{p}{\ell}\Big)_{4}\Big(\frac{\ell}{p}\Big)_{4}=-1$ where $N_{F_{1}/F}(\eta)=\pm\epsilon_{\ell}$ follows from $N_{F_{1}/\mathbb{Q}}(\eta)=-1$ (cf. \cite[p.15, section 3.5]{V}). Therefore we obtain $\mathrm{rank}\;A(F_{1}(\sqrt{p}))=0$ and $|A(k_{n}(\sqrt{p}))|=\frac{1}{2}|A(k_{n})|$. By Proposition \ref{abelian 2-class field with 2-rank=2}, $G(k_{n})$ is abelian for each integer $n\ge0$ and hence $G(k_{\infty})$ is also abelian. Moreover, by $\lambda_{2}^{-}(k)=2$ and $\mathrm{rank}\;X(k_{\infty})=2$, $G(k_{\infty})=X(k_{\infty})\cong \mathbb{Z}_{2}\oplus\mathbb{Z}_{2}$.

We assume that $m$ satisfies $\mathrm{(ii)}(b)$. 
By $t_{0}=2$ and $t_{n}=3\;(n\ge1)$, we have $\mathrm{rank}\;A(k)=1$, $\mathrm{rank}\;A(k_{1})=2$ and $\mathrm{rank}\;A(k_{n})\le3\;(n\ge2)$. Since $X(F_{\infty})$ is trivial, $X(k_{\infty})=X(k_{\infty})^{-}$. Now, for each integer $n\ge0$, we put $k_{n}^{\vee}=k_{n}^{+}(\sqrt{-\pi_{n}p\epsilon_{\ell}\sqrt{\ell}})$, the maximal real subfield of which is $F_{n}$. Then $k_{n}^{\vee}/F_{n}$ is essentially ramified, i.e. $Q(k_{n}^{\vee})=1$. By \cite[Proposition 4.1]{B}, $X(k_{\infty})$ is a free $\mathbb{Z}_{2}$-module with $\lambda_{2}^{-}(k)=2$ and hence $X(k_{\infty})\cong\mathbb{Z}_{2}\oplus\mathbb{Z}_{2}$. It follows that $\mathrm{rank}\;A(k_{n})=2\;(n\ge1)$. From $|X(\mathbb{Q}_{\infty}(\sqrt{\ell},\sqrt{p}))|=1$, $A(F_{n}(\sqrt{p}))=0\;(n\ge0)$ and $|A(k_{n}(\sqrt{p}))|=\frac{1}{2}|A(k_{n})|$. This implies that $G(k_{\infty})$ is abelian and $G(k_{\infty})=X(k_{\infty})\cong\mathbb{Z}_{2}\oplus\mathbb{Z}_{2}$.
\end{proof}

\subsubsection{Metacyclic cases}

\begin{prop}\label{metacyclic type 5 mod 8}
  Let $p$ and $q$ be prime numbers relatively prime to $\ell$ such that $p\equiv1$, $q\equiv3\;\mathrm{mod}\;4$. If one of the following conditions holds, $G(k_{\infty})$ is not metacyclic. \\
  $(1)$ $m=q$.\\
  $(2)$ $m=p\equiv1\;\mathrm{mod}\;8$, $\displaystyle\Big(\frac{p}{\ell}\Big)=1$.\\
  $(3)$ $m=p\equiv1\;\mathrm{mod}\;8$, $\displaystyle\Big(\frac{p}{\ell}\Big)=-1$.\\
  $(4)$ $m=p\equiv5\;\mathrm{mod}\;8$, $\displaystyle\Big(\frac{p}{\ell}\Big)=1$, $\displaystyle\Big(\frac{p}{\ell}\Big)_{4}\Big(\frac{\ell}{p}\Big)_{4}=1$.\\
  $(5)$ $m=p\equiv5\;\mathrm{mod}\;8$, $\displaystyle\Big(\frac{p}{\ell}\Big)=-1$, $|X(\mathbb{Q}_{\infty}(\sqrt{\ell},\sqrt{p}))|\ne1$.
\end{prop}

\begin{proof}
If $G(k_{\infty})$ is metacyclic, then $t_{n}\le3$ for each integer $n\ge0$ from Lemma \ref{abelian 2-class field tower rank} (2) and Lemma \ref{rank Inequality 1 mod 8}.
If $m$ satisfies $(1)$ or $(2)$, then $t_{1}\ge4$, and hence $G(k_{\infty})$ is not metacyclic.
If $m$ satisfies $(3)$, then $p$ splits in $\mathbb{Q}_{1}/\mathbb{Q}$, the primes above $p$ of $\mathbb{Q}_{1}$ is inert in $F_{1}/\mathbb{Q}_{1}$, and therefore that in $F_{1}$ splits in $F_{2}/F_{1}$. Since $t_{2}=5$, $G(k_{\infty})$ is not metacyclic.

Assume that $m$ satisfies (4) or (5). Then $\mathrm{rank}\;A(k_{n})\le2\;(n\ge0)$ and $k_{n}(\sqrt{p})/k_{n}$ is an unramified quadratic extension. If $G(k_{n})$ (resp. $G(k_{\infty})$) is metacyclic, then $G(k_{n}(\sqrt{p}))$ (resp. $G(k_{\infty}(\sqrt{p}))$ is also metacyclic. To show that $G(k_{\infty})$ is not metacyclic, it suffices to show that $\mathrm{rank}\;A(k_{n}(\sqrt{p}))\ge3$ or $\mathrm{rank}\;X(k_{\infty}(\sqrt{p}))\ge3$. In this case, the number of primes that ramify is small, and the method based on Proposition \ref{2-rank of ideal class group} is difficult to apply because it requires the computation of the unit group. For this reason, we use another method. By using Kida's formula (\ref{Kida's formula}), $\lambda_{2}^{-}(k(\sqrt{p}))=2$, and therefore it suffices to show that $\mathrm{Tor}_{\mathbb{Z}_{2}}X(k_{\infty})\ne0$.

Since $k(\sqrt{p})$ contains a subfield $F^{\prime}=\mathbb{Q}(\sqrt{p\ell})$ in which $2$ splits, any prime lying above $2$ of $k_{n}$ splits in $k_{n}(\sqrt{p})/k_{n}$ and that of $F_{n}^{\prime}$ can only be inert in $k_{n}(\sqrt{p})/F_{n}^{\prime}$. Then, $|D(k_{n}(\sqrt{p}))|\le|D(F_{n})|$ holds. By \cite[Theorem (5)]{F}, $|D(F_{n}^{\prime})|$ is bounded as $n\to\infty$, and hence $\varprojlim{D(k_{n}(\sqrt{p}))}\subset\mathrm{Tor}_{\mathbb{Z}_{2}}X(k_{\infty}(\sqrt{p}))$. We show that $\varprojlim{D(k_{n}(\sqrt{p}))}\ne0$. Now, 
$\varprojlim{D(k_{n}(\sqrt{p}))}\ne0$ $\iff$ $D(k_{n}(\sqrt{p}))\ne0\;(n\gg0)$ $\iff$ a prime lying over $2$ of $k_{n}(\sqrt{p})$ is inert in $L(k_{n}(\sqrt{p}))\;(n\gg0)$. We consider an unramified quadratic extension $k_{1}(\sqrt{p})/k(\sqrt{2p})$. There exists a unique prime ideal $\mathfrak{P}$ above $2$ of $k(\sqrt{2p})$ such that $\mathfrak{P}^{2}$ is a principal ideal generated by $2$. Since $\mathfrak{P}$ splits in $k_{1}(\sqrt{p})$, if $\mathfrak{P}$ is inert in $L(k(\sqrt{2p}))$, then any prime lying over $2$ of $k_{1}(\sqrt{p})$ is inert in $L(k_{1}(\sqrt{p}))$. Thus, it remains only to show that $\mathfrak{P}$ is not a principal ideal.

\begin{lem}\label{principla proof unit group}
  $E_{F(\sqrt{2p})}^{+}=E_{F(\sqrt{2p})}^{2}$ where $F(\sqrt{2p})=\mathbb{Q}(\sqrt{\ell},\sqrt{2p})$ is a subfield of $k(\sqrt{2p})$.
\end{lem}

\begin{proof}
As in the proof of Lemma \ref{rank Inequality 5 mod 8}, by R\'{e}dei-Reichardt theorem (cf. \cite{DD,EE}), we obtain $N_{\mathbb{Q}(\sqrt{2p})/\mathbb{Q}}(\epsilon_{2p})=N_{\mathbb{Q}(\sqrt{2p\ell})/\mathbb{Q}}(\epsilon_{2p\ell})=-1$, $A(\mathbb{Q}(\sqrt{2p}))\cong\mathbb{Z}/2\mathbb{Z}$, and $A(\mathbb{Q}(\sqrt{2p\ell}))\cong\mathbb{Z}/2\mathbb{Z}\oplus\mathbb{Z}/2\mathbb{Z}$. Applying Kuroda's class number formula (cf. \cite[p.247, section1]{J}) to $F(\sqrt{2p})/\mathbb{Q}$, $|A(F(\sqrt{2p}))|=2\cdot q(F(\sqrt{2p}))=2\;\mathrm{or}\;4$. Since $F_{1}(\sqrt{p})/F(\sqrt{2p})$ is an unramified quadratic extension, if $|A(F(\sqrt{2p}))|=2$, then $|A(F_{1}(\sqrt{p}))|=1$. However, if $p$ satisfies (4), then $|A(F_{1}(\sqrt{p}))|\ne1$ from \cite[Lemma 1.3(5)]{E}, and if $p$ satisfies (5), then by the assumption that $|X(\mathbb{Q}_{\infty}(\sqrt{\ell},\sqrt{p}))|\ne1$, $|A(F_{1}(\sqrt{p}))|\ne1$ holds. Consequently, we obtain $q(F(\sqrt{2p}))=2$ and $\sqrt{\epsilon_{\ell}\epsilon_{2p}\epsilon_{2p\ell}}\in E_{F(\sqrt{2p})}$. This implies $E_{F(\sqrt{2p})}^{+}=E_{F(\sqrt{2p})}^{2}$.
\end{proof}

Since $k(\sqrt{2p})/F(\sqrt{2p})$ is essentially ramified, $Q(k(\sqrt{2p}))=1$, and $E_{k(\sqrt{2p})}=E_{F(\sqrt{2p})}$. Suppose that $\mathfrak{P}$ is a principal ideal. Put $\mathfrak{P}=(\alpha)$ where $\alpha\in k(\sqrt{2p})$. It follows from $\mathfrak{P}^{2}=(2)$ that there exists $\epsilon\in E_{k(\sqrt{2p})}$ such that $2\epsilon=\alpha^{2}$. From $\alpha^{2}=2\epsilon\in F(\sqrt{2p})$, $\epsilon=\frac{\alpha^{2}}{2}$ is a totally positive unit of $F(\sqrt{2p})$. By Lemma \ref{principla proof unit group}, there is some $\xi\in E_{F(\sqrt{2p})}$ such that $\epsilon=\xi^{2}$. Then $2=\frac{\alpha^{2}}{\epsilon}=(\frac{\alpha}{\xi})^{2}$ implies $\sqrt{2}\in k(\sqrt{2p})$. This is contradiction to $\sqrt{2}\notin k(\sqrt{p})$.

From the above argument, $\mathrm{rank}\;X(k_{\infty}(\sqrt{p}))\ge3$, and hence $G(k_{\infty})$ and $G(k_{\infty}(\sqrt{p}))$ are not metacyclic.
  
\end{proof}

\begin{proof}[Proof of main theorem case $2$ $\mathrm{(2)}$ metacyclic cases]
Assume that $G(k_{\infty})$ is metacyclic. From $t_{n}\le3$ for $n\ge0$, the number of prime divisors of $m$ is at most one. If $m=1$, then $G(k_{\infty})=1$ is metacyclic. If $m$ is a prime number, then by Proposition \ref{metacyclic type 5 mod 8}, $m$ satisfies (ii)(a) or (ii)(b). Since $\mathbb{Z}_{2}\oplus\mathbb{Z}_{2}$ is metacyclic, $G(k_{\infty})$ is metacyclic.
\end{proof}

\end{document}